\documentclass[10pt]{article}
\usepackage{amsmath,amssymb,amsthm,booktabs,tikz}
\usepackage[bottom=1.5in]{geometry}
\usepackage[hidelinks]{hyperref}

\newtheorem{theorem}{Theorem}
\newtheorem{lemma}[theorem]{Lemma}
\newtheorem{corollary}[theorem]{Corollary}
\newtheorem{question}[theorem]{Question}
\newcommand{\lp}{\ell_1^+}
\newcommand{\lpp}{\ell_2^+}
\newcommand{\lm}{\ell^-}
\newcommand{\rmone}{r_1^-}
\newcommand{\rmtwo}{r_2^-}
\newcommand{\rp}{r^+}
\newcommand{\tm}{t^-}
\definecolor{positive}{RGB}{204,226,245}
\definecolor{negative}{RGB}{255,224,174}
\definecolor{ink}{RGB}{25,70,111}
\title{\textbf{Hypohamiltonian and hypotraceable graphs\\ of arbitrarily high connectivity}}
\author{
Jorik Jooken
\thanks{Mathematical Institute, Leiden University, 2333 CA Leiden, 
the Netherlands.\\ E-mail: 
\protect\href{mailto:j.jooken@math.leidenuniv.nl}
{\protect\mbox{\protect\nolinkurl{j.jooken@math.leidenuniv.nl}}}}
\thanks{Department of Computer Science, KU Leuven Kulak, 8500 Kortrijk, 
Belgium.\\ E-mail: 
\protect\href{mailto:jorik.jooken@kuleuven.be}
{\protect\mbox{\protect\nolinkurl{jorik.jooken@kuleuven.be}}}}
}

\date{}
\begin{document}
\maketitle

\begin{abstract}
In 1978, Thomassen asked which integers occur as the connectivity or the minimum degree of a hypohamiltonian graph. We answer this question by showing that for every $k\geq 3$ and every even $n\geq 102k+140$ there exists a hypohamiltonian graph of order $n$ with connectivity and minimum degree $k$. For every $k\geq 3$ we also construct hypotraceable graphs with connectivity and minimum degree $k$ of every sufficiently large even order, thereby answering a question of Zamfirescu. Together these two results settle a problem posed by Gr\"unbaum in 1974 on the intersection of all longest cycles or all longest paths in graphs of high connectivity.
\end{abstract}

\section{Introduction}

A graph $G$ is \emph{hypohamiltonian} if $G$ has no Hamiltonian cycle, but $G-v$ has a Hamiltonian cycle for every $v\in V(G)$. Similarly, a graph $G$ of order at least three is \emph{hypotraceable} if $G$ has no Hamiltonian path, but $G-v$ has a Hamiltonian path for every $v\in V(G)$. Throughout, graphs are finite, simple and undirected and have at least one vertex. We denote the (vertex-)connectivity and minimum degree of $G$ by $\kappa(G)$ and $\delta(G)$, respectively.

The best-known hypohamiltonian graph is the Petersen graph~\cite{Sousselier63}. Another example is the Coxeter graph~\cite{Bondy72}. The existence of hypotraceable graphs proved more elusive. Gr\"unbaum~\cite[Remark~7]{Gr74} relates that he had conjectured their nonexistence in an earlier version of his paper. Horton~\cite{H73} constructed a $3$-connected hypotraceable graph of order $40$. More recently, the author constructed an infinite family of bipartite hypotraceable graphs~\cite{JJ26}, thereby answering a question of Gr\"otschel~\cite{Bondy95,BondyMurty08}. Thomassen~\cite{T74} gave a construction of hypotraceable graphs from hypohamiltonian graphs with cubic vertices. The graphs obtained in this way have connectivity two.

Hypohamiltonian and hypotraceable graphs play a pivotal role in combinatorial optimisation. More precisely, Gr\"otschel~\cite{G80} showed that certain hypohamiltonian and hypotraceable graphs induce facets of the monotone symmetric travelling salesman polytope, which themselves are important for cutting plane algorithms.

Clearly, every hypohamiltonian graph is $3$-connected (and therefore has minimum degree at least $3$), since the deletion of any vertex leaves a Hamiltonian and hence a $2$-connected graph. In 1978, Thomassen~\cite[Problem~4, p.~569]{Thomassen78} asked the following well-known question.

\begin{question}[Thomassen, 1978]\label{q:main}
For which integers $k$ does there exist a hypohamiltonian graph of connectivity (or minimum degree) $k$?
\end{question}

Among other things, the importance of this problem can be seen from its inclusion in classical textbooks. In his chapter in the \emph{Handbook of Combinatorics}, Bondy~\cite[Problem~4.55, p.~54]{Bondy95} asked whether there exists a hypohamiltonian graph of minimum degree at least four, i.e., an easier question than Thomassen's original question. This formulation of the minimum degree problem also appears in the list of unsolved problems in Bondy and Murty's \emph{Graph Theory}~\cite{BondyMurty08}. 

The problem was revisited by Thomassen and Zamfirescu~\cite[p.~335]{TZ21} and by Zamfirescu~\cite[Section~2]{Z23}. Since $\kappa(G)\leq\delta(G)$, the existence of a $4$-connected hypohamiltonian graph would also give an affirmative answer to the minimum degree problem. Goedgebeur, Renders, Wiener and Zamfirescu~\cite{GRWZ24} described the $4$-connectivity question as ``one of the most important unresolved problems related to hypohamiltonicity''.

The distinction between minimum and average degree is striking here. Thomassen~\cite{Thomassen81} showed that the maximum number of edges of a hypohamiltonian graph of order $n$ is asymptotic to $n^2/4$. Thus, even though examples were known with average degree asymptotic to $n/2$, all known examples had minimum degree three and it was not clear whether vertices of degree three were unavoidable.

For \emph{planar} hypohamiltonian graphs, the minimum degree and the connectivity are both necessarily equal to three. Indeed, Tutte's theorem~\cite{Tutte56} that every $4$-connected planar graph is Hamiltonian settles the assertion about connectivity. The assertion about minimum degree requires a separate argument. Thomassen, who had constructed the first planar hypohamiltonian graphs~\cite{Thomassen76}, proved in the paper in which he posed Question~\ref{q:main} that every planar hypohamiltonian graph contains a cubic vertex~\cite{Thomassen78}. Zamfirescu~\cite{Z19} subsequently showed that every such graph contains at least four cubic vertices and that even a hypohamiltonian graph of crossing number one must contain a cubic vertex.

Our first result establishes for each $k \geq 3$ the existence of an infinite family of hypohamiltonian graphs with connectivity and minimum degree $k$.

\begin{theorem}\label{thm:main}
For every integer $k\geq 3$ and every even integer $n\geq 102k+140$, there exists a hypohamiltonian graph $G$ of order $n$ satisfying
\[
\kappa(G)=\delta(G)=k.
\]
\end{theorem}

In his list of seven problems on hypohamiltonian and almost hypohamiltonian graphs, C.~T. Zamfirescu~\cite[Problem~4(a)]{Z16} recalled Thomassen's question about $4$-connectivity and asked its analogue for paths.

\begin{question}[C.~T. Zamfirescu, 2016]\label{q:path}
Do $4$-connected hypotraceable graphs exist?
\end{question}

The answer to this question follows from our second result. For $k\geq 3$, let $s_k$ denote the least odd integer greater than or equal to $k/2$.

\begin{theorem}\label{thm:path}
For every integer $k\geq 3$ and every even integer $n\geq 3s_k(102k+140)$, there exists a hypotraceable graph $W$ of order $n$ satisfying
\[
 \kappa(W)=\delta(W)=k.
\]
\end{theorem}

Both theorems are relevant to a problem concerning longest cycles and longest paths. Let $C_k^1$ be the least order of a $k$-connected graph in which no vertex belongs to every longest cycle. Define $P_k^1$ analogously for longest paths. In either case the value is infinity if no such graph exists. In 1974, Gr\"unbaum~\cite[Remark~4, p.~36]{Gr74} raised the question of the finiteness of both numbers for $k\geq 4$, pointing out the difficulty of extending the methods used for $k\leq 3$. T.~Zamfirescu~\cite[p.~232]{Zam76} specifically asked about $P_4^1$ and $C_4^1$. Thomassen~\cite[Problem~5, p.~569]{Thomassen78} formulated the problem as follows.

\begin{question}[Gr\"unbaum, 1974]\label{q:long}
Are $C_k^1$ or $P_k^1$ finite for some $k\geq 4$?
\end{question}

In a hypohamiltonian graph of order $n$, each vertex is missed by a cycle of length $n-1$, which is necessarily a longest cycle. Similarly, in a hypotraceable graph each vertex is missed by a longest path. Our two results therefore settle Gr\"unbaum's problem in a strong form and we obtain the following bounds\footnote{We have made no attempt to optimise these bounds, preferring to keep the proofs as simple as possible.}.

\begin{corollary}\label{cor:long}
For every $k\geq 3$,
\[
 C_k^1\leq 102k+140 \qquad\text{and}\qquad P_k^1\leq 3s_k(102k+140).
\]
In particular, $C_4^1\leq 548$ and $P_4^1\leq 4932$.
\end{corollary}

A non-Hamiltonian graph is \emph{almost hypohamiltonian} if precisely one of its vertex-deleted subgraphs is non-Hamiltonian. C.~T. Zamfirescu~\cite{Z15} constructed $4$-connected almost hypohamiltonian graphs and asked whether $5$-connected examples exist~\cite[Problem~4(b)]{Z16}. As he observed, a positive answer to Question~\ref{q:path} suffices.

\begin{corollary}
For every integer $k\geq 4$ there is an almost hypohamiltonian graph of connectivity and minimum degree $k$. In particular, there is such a graph of connectivity five and order $4933$.
\end{corollary}
\begin{proof}
Add a universal vertex $w$ to a graph $W$ given by Theorem~\ref{thm:path} with parameter $k-1$. This increases both the connectivity and the minimum degree by one. A Hamiltonian cycle of the resulting graph would yield a Hamiltonian path of $W$ on deleting $w$. Also, $W$ itself has no Hamiltonian cycle, since it has no Hamiltonian path. For any $z\in V(W)$, joining the ends of a Hamiltonian path of $W-z$ to $w$ gives the required Hamiltonian cycle after deleting $z$.
\end{proof}

\section{A bipartite building block}\label{sec:block}

Let $m_1,\ldots,m_5$ be integers at least three. For $1\leq i\leq 5$, let $Q_i$ be a complete bipartite graph with partite sets $A_i$ and $B_i$, where
\[
 |A_i|=m_i,\qquad |B_i|=m_i+d_i,\qquad
 (d_1,d_2,d_3,d_4,d_5)=(1,1,2,2,1).
\]
We take the graphs $Q_i$ pairwise disjoint. We use $A_i^{j}$ and $B_i^{j}$ for the $j$th vertices of the respective sets, starting at $j=1$.

We now define the graph $D=D(m_1,\ldots,m_5)$. First, join every vertex of $A_i$ to every vertex of $A_{i+1}$ for $1\leq i\leq 4$. Add the four edges
\[
 B_2^{j}B_3^{j}\quad\mbox{and}\quad B_4^{j}B_5^{j}\qquad (j=1,2).
\]
Finally add seven vertices with the neighbourhoods given in Table~\ref{tab:neighbours}. We group six of them into two triples
\[
 L_0=\{\lp,\lpp,\lm\},\qquad R_0=\{\rmone,\rmtwo,\rp\}.
\]
The seventh vertex is $\tm$. We now assign a sign to vertices. The superscripts of the seven vertices $\lp,\lpp,\lm, \rmone,\rmtwo,\rp, \tm$ give the signs in the bipartition of $D$. In Section~\ref{sec:construction} we will later join copies of $D$ using the two disjoint sets $L=L_0\cup A_4$ and $R=R_0\cup A_5$.

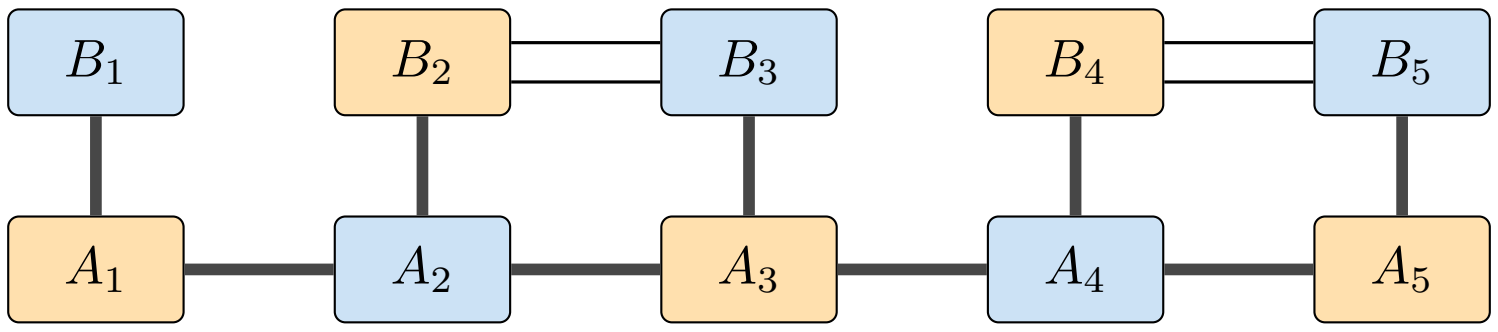
\begin{figure}[htbp]
\centering
\begin{tikzpicture}[x=2.16cm,y=1.37cm,
 set/.style={draw,rounded corners=2pt,minimum width=1.16cm,minimum height=7mm},
 allpairs/.style={line width=2.2pt,black!72}]
\foreach \i in {1,...,5}{
 \ifodd\i \def\ca{negative}\def\cb{positive}\else\def\ca{positive}\def\cb{negative}\fi
 \node[set,fill=\ca] (a\i) at (\i,0) {$A_{\i}$};
 \node[set,fill=\cb] (b\i) at (\i,1) {$B_{\i}$};
 \draw[allpairs] (a\i)--(b\i);
}
\foreach \i/\j in {1/2,2/3,3/4,4/5} \draw[allpairs] (a\i)--(a\j);
\foreach \i/\j in {2/3,4/5}{
 \foreach \h in {-1.3,1.3}
  \draw[line width=.6pt] ([yshift=\h mm]b\i.east)--([yshift=\h mm]b\j.west);
}
\end{tikzpicture}
\caption{The graph $D-(L_0\cup R_0\cup\{\tm\})$. Each rectangle represents an independent set. A thick line represents all edges between the two sets, whereas two thin lines represent a matching of size two. Blue and orange indicate positive and negative vertices, respectively.}\label{fig:blocks}
\end{figure}

\begin{table}[htbp]
\centering
\caption{The neighbourhoods of the seven additional vertices in $D$.}\label{tab:neighbours}
\begin{tabular}{cl@{\qquad\qquad}cl}
\toprule
$x$&$N_D(x)$&$x$&$N_D(x)$\\\midrule
$\lp$&$A_1\cup\{A_5^{1}\}$&$\rmone$&$B_1\cup B_3\cup\{A_4^{1}\}$\\
$\lpp$&$B_4\cup A_5$&$\rmtwo$&$B_3\cup A_4$\\
$\lm$&$B_5\cup\{B_1^{1}\}$&$\rp$&$A_3\cup B_2\cup B_4\cup\{\tm\}$\\
\midrule
$\tm$&$B_1\cup A_2\cup\{\rp\}$&&\\
\bottomrule
\end{tabular}
\end{table}

As in Figure~\ref{fig:blocks}, give the vertices of $B_1,B_3,B_5,A_2,A_4$ sign $+$ and those of the other five sets sign $-$. Every edge of $D$ joins vertices of opposite signs. Note that $\lm$ is the only negative vertex of $L$, and $\rp$ is the only positive vertex of $R$.

Put $M=\sum_{i=1}^5 m_i$. There are $M+d_1+d_3+d_5+3=M+7$ positive vertices and $M+d_2+d_4+4=M+7$ negative vertices. Thus $D$ is a balanced bipartite graph of order $2M+14$.

\subsection{Two disjoint paths}\label{sec:two}

We call a path with one end in $L$ and the other in $R$ an $L$--$R$ path. We shall need to know how two disjoint $L$--$R$ paths can span $D$ when their ends on each side have opposite signs. Two of the four ends are then forced, namely $\lm$ and $\rp$. The next lemma restricts the other two, independently of how the ends are paired.

\begin{lemma}\label{lem:two}
Suppose that two vertex-disjoint $L$--$R$ paths span $D$ and that their ends in $L$ are $\lm,x$ and their ends in $R$ are $\rp,y$. Then
\[
 y\neq \rmone \qquad\text{and}\qquad
 y\in A_5\ \Longrightarrow\ x=\lp.
\]
\end{lemma}

\begin{proof}
Let $F$ be the union of the paths. We shall use the following observation. From every vertex of $F$ we can follow its path to its end in $R$ without passing through $x$ or $\lm$ as an internal vertex. Thus if a nonempty set of vertices contains neither $\rp$ nor $y$, some edge of $F$ must lead from that set to a vertex outside it other than $\lm$ and $x$.

Write $e(X,Y)$ for the number of edges of $F$ between disjoint sets $X$ and $Y$, omitting braces for singletons. For each $i$, let $a_i$ be the number of edges of $F$ leaving $Q_i$ at a vertex of $A_i$, plus the number of ends of the two paths that lie in $A_i$. Define $b_i$ similarly for $B_i$. Counting the edges of $F$ within $Q_i$ from each side gives $2|A_i|-a_i=2|B_i|-b_i$.

Thus
\begin{equation}\label{eq:balance}
 b_i=2d_i+a_i\geq 2d_i.
\end{equation}
If $b_i=2d_i$, then no path ends in $A_i$ and no edge of $F$ leaves $Q_i$ at $A_i$.

\smallskip
\noindent\emph{Case 1. The neighbour of $\rp$ in $F$ does not belong to $B_4$.}
Then
\[
 4\leq b_4=e(B_4,B_5)+e(B_4,\lpp)\leq 2+2.
\]
Hence $a_4=0$ and $\lpp$ has two neighbours in $B_4$. This leaves only $\lp$ as a possibility for $x$. Moreover, the only possible neighbours of $V(Q_4)\cup V(Q_5)\cup\{\lpp\}$ outside this set in $F$ are $\lp$ and $\lm$. By the opening observation the set must contain $y$, so in fact $y\in A_5$.

\smallskip
\noindent\emph{Case 2. The neighbour of $\rp$ in $F$ belongs to $B_4$.}
Now $2\leq b_2=e(B_2,B_3)\leq 2$, so $a_2=0$. In particular, $\tm$ has both neighbours in $B_1$, since neither $A_2$ nor $\rp$ is available.

We first show that $\rmone$ has a neighbour outside $B_1$ in $F$. Otherwise
\[
 4\leq b_3=e(B_2,B_3)+e(B_3,\rmtwo)\leq 2+2.
\]
This forces $a_3=0$ and both neighbours of $\rmtwo$ to lie in $B_3$. No edge of $F$ then leaves $V(Q_2)\cup V(Q_3)\cup\{\rmtwo\}$, although this set contains neither end in $L$, a contradiction.

If $x=\lp$, it only remains to exclude $y=\rmone$. Suppose that $y=\rmone$. Then the only neighbour of $\rmone$ lies outside $B_1$. The only possible neighbours of $V(Q_1)\cup\{\tm\}$ outside this set in $F$ are therefore $\lp$ and $\lm$, contrary to the opening observation.

Suppose finally that $x\neq\lp$. We show that $y=\rmtwo$. In $Q_1$ the two edges from $\tm$ to $B_1$ account for the difference $b_1-a_1=2$. Thus
\[
 e(B_1,\rmone)+e(B_1,\lm)=e(A_1,\lp).
\]
Since $\lp$ has degree two in $F$ and $\lm$ has degree one, this gives
\[
 e(B_1,\rmone)=1+e(B_5,\lm)-e(A_5,\lp).
\]
Since $\rmone$ has a neighbour outside $B_1$, the left-hand side is at most one. On the other hand, at most two edges join $B_4$ to $B_5$, so
\[
 e(B_5,\lm)\geq b_5-2=a_5\geq e(A_5,\lp).
\]
Thus $e(B_1,\rmone)=1$ and both inequalities are equalities. As $\rmone$ has a neighbour both inside and outside $B_1$, it cannot be $y$. Moreover, $a_5=e(A_5,\lp)$, leaving no path end in $A_5$. Hence $y=\rmtwo$, as claimed.
\end{proof}

\subsection{A single spanning path}\label{sec:one}

For a single spanning path between $L_0$ and $R_0$, the only restriction on the ends is the one imposed by bipartiteness.

\begin{lemma}\label{lem:one}
The graph $D$ has the following properties.
\begin{enumerate}
\item[(i)] For any two vertices of opposite signs, one in $L_0$ and the other in $R_0$, there is a Hamiltonian path in $D$ joining them.
\item[(ii)] For each vertex $z$ of $D$, there is a Hamiltonian path in $D-z$ with one end in $L_0$ and the other in $R_0$. Both ends have sign opposite to that of $z$.
\end{enumerate}
\end{lemma}

\begin{proof}
First suppose that $m_1=\cdots=m_5=3$. The graph $D$ then has $44$ vertices. The paths in Table~\ref{tab:paths} are written using a single letter for each vertex. In this notation the two matchings between the $B_i$ consist of the edges $EI,FJ,NS,OT$, and the four other individually specified edges are $tv,uj,pm,qA$.

\begin{table}[p]
\centering
\caption{Spanning paths for Lemma~\ref{lem:one} when $m_1=\cdots=m_5=3$. Within each partite set, the letters are listed in order of increasing superscript. A dash indicates that no vertex is deleted.}\label{tab:paths}
\[
\begin{array}{c|ccccc}
 i&1&2&3&4&5\\ \hline
 A_i & a,b,c & d,e,f & g,h,i & j,k,l & m,n,o\\
 B_i & A,B,C,D & E,F,G,H & I,J,K,L,M & N,O,P,Q,R & S,T,U,V
\end{array}
\]
\[
\begin{array}{c|ccc|ccc|c}
 \text{Vertex}&\lp&\lpp&\lm&\rmone&\rmtwo&\rp&\tm\\ \hline
 \text{Letter}&p&r&q&u&w&v&t
\end{array}
\]
\medskip
\renewcommand{\arraystretch}{1.03}
\begin{tabular}{c@{\qquad}l}
\toprule
Deleted vertex & Path\\
\midrule
$-$ & \texttt{pmSNrPkQlRjOTnUoVqAtBbCcDadEIgJFeGfHvhKwLiMu}\\
$-$ & \texttt{qSNrPkQlRjOTnUoVmpbBtCcDaAuIEdGeHfFJwKgLhMiv}\\
$-$ & \texttt{rNSqAtBbCcDapmUnVoTOkPlQjRvgIEdGeHfFJwKhLiMu}\\
$-$ & \texttt{pmSNrPkQlRjOTnUoVqAtBbCcDadEIgJFeGfHvhKuLiMw}\\
$-$ & \texttt{rNSqAtBbCcDapmUnVoTOkPlQjRvgIEdGeHfFJuKhLiMw}\\
\midrule
$a$ & \texttt{pmSNrPkQlRjOTnUoVqAtBbCcDuIEdGeHfFJwKgLhMiv}\\
$A$ & \texttt{qSNrPkQlRjOTnUoVmpbBcCaDtdEIgJFeGfHvhKwLiMu}\\
$d$ & \texttt{qSNrPkQlRjOTnUoVmpbBtCcDaAuIEvGeHfFJgKhLiMw}\\
$E$ & \texttt{pmSNrPkQlRjOTnUoVqAtBbCcDadGeHfFJwIuKgLhMiv}\\
$g$ & \texttt{pmSNrPkQlRjOTnUoVqAtBbCcDadEIwKuLhMiJFeGfHv}\\
$I$ & \texttt{qSNkwKgLhMiJFdEeGfHvPrQlRjOTnUoVmpbBtCcDaAu}\\
$j$ & \texttt{qSNrPvQkRlOTnUoVmpbBtCcDaAuIEdGeHfFJgKhLiMw}\\
$N$ & \texttt{pmSqUnVoTOrPkQlRjwIEdbBtCcDaAuKgLhMiJFeGfHv}\\
$m$ & \texttt{pbBtCcDaAuIEdGeHfFJgKhLiMwkNSqUnVoTOrPlQjRv}\\
$S$ & \texttt{qAtBbCcDapmUnVoTOrNkPlQjRvgIEdGeHfFJwKhLiMu}\\
\midrule
$t$ & \texttt{pmSNrPkQlRjOTnUoVqAbBcCaDuIEdGeHfFJwKgLhMiv}\\
$p$ & \texttt{qAtBbCcDadEIgJFeGfHvNSnUoVmTOrPkQlRjwKhLiMu}\\
$q$ & \texttt{pbBtCcDaAuIEdGeHfFJgKhLiMwkNSnUoVmTOrPlQjRv}\\
$r$ & \texttt{qSNvPkQlRjOTnUoVmpbBtCcDaAuIEdGeHfFJgKhLiMw}\\
$u$ & \texttt{pmSNrPkQlRjOTnUoVqAtBbCcDadEIwKgLhMiJFeGfHv}\\
$v$ & \texttt{qSNrPkQlRjOTnUoVmpbBtCcDaAuIEdGeHfFJgKhLiMw}\\
$w$ & \texttt{pmSNrPkQlRjOTnUoVqAtBbCcDadEIuKgLhMiJFeGfHv}\\
\bottomrule
\end{tabular}
\end{table}

The first five paths realise all five possible pairs of ends in~(i). For~(ii) it suffices to consider the seven additional vertices and the first vertex of each partite set. To see this, note that the ends of either two-edge matching can be interchanged simultaneously on its two sides by an automorphism fixing the seven additional vertices. This deals with the second vertex of each of $B_2,B_3,B_4,B_5$. Every other vertex $z$ still to be considered has its neighbourhood contained in that of the first vertex $z'$ of its partite set. In the path omitting $z'$, replace $z$ by $z'$. The resulting path omits $z$ and has the same ends.

Every path obtained so far uses an edge of each $Q_i$. This allows us to increase any $m_i$ by one. Add vertices $a^*$ to $A_i$ and $b^*$ to $B_i$ at the end of their respective orderings. In each path replace an edge $ab$ of $Q_i$, with $a\in A_i$ and $b\in B_i$, by the 4-vertex subpath $a\,b^*\,a^*\,b$.

This gives all paths required in~(i) and those in~(ii) for the deletion of any old vertex. For the deletion of $a^*$, interchange $a^*$ and $A_i^3$ in the extended graph. They have identical neighbourhoods, so this takes the path omitting $A_i^3$ to a path omitting $a^*$. The same argument applies to $b^*$ and $B_i^3$. All these paths still use an edge of every $Q_i$, so we may repeat the operation.
\end{proof}

\section{Hypohamiltonian graphs}\label{sec:construction}

We construct a family of hypohamiltonian graphs in which certain vertices may be used to join three graphs from the family to form a hypotraceable graph.

\subsection{The construction}

Fix $k\geq 3$ and an odd positive integer $s$. Take $s$ disjoint copies $J_1,\ldots,J_s$ of $K_{k,k}$. In each $J_j$ denote the two partite sets by $U^+=\{u_1^+,\ldots,u_k^+\}$ and $U^-=\{u_1^-,\ldots,u_k^-\}$, and give their vertices signs $+$ and $-$, respectively.

Arrange $J_1,\ldots,J_s$ in cyclic order. Between $J_j$ and $J_{j+1}$, with indices taken modulo $s$, place ten disjoint copies $D_0,\ldots,D_9$ of the graph of Section~\ref{sec:block}, in this order. We reuse the labels $D_0,\ldots,D_9$ between each successive pair $J_j,J_{j+1}$. In each copy we may choose the five parameters $m_i\geq k$ independently. We thus have a cyclic sequence of $11s$ graphs, which we call the \emph{members} of the sequence.

We call the set of edges that we add between two consecutive members a \emph{link}. A pair $(a,b)$ denotes an edge from the vertex labelled $a$ in the first graph mentioned to the vertex labelled $b$ in the second. For each $j$ add the following eleven links, which together with $D_0,\ldots,D_9$ form the \emph{chain} from $J_j$ to $J_{j+1}$.

\begin{enumerate}
\item For $i=0,2,4,6,8$, join $D_i$ to $D_{i+1}$ by the edges $(\rmone,\rmtwo),(\rmtwo,\rmone),(\rp,\rp)$ and all edges between the two sets $A_5$. We call this an $R$-link.
\item For $i=1,3,5,7$, join $D_i$ to $D_{i+1}$ by the edges $(\lp,\lpp),(\lpp,\lp),(\lm,\lm)$ and all edges between the two sets $A_4$. We call this an $L$-link.
\item Join $D_0$ to $J_j$ by $(\lp,u_2^+),(\lpp,u_3^+),(\lm,u_2^-)$ and $D_9$ to $J_{j+1}$ by $(\lp,u_1^+),(\lpp,u_2^+),(\lm,u_1^-)$. In each case also add all edges between $A_4$ and $U^+$. We count both links as $L$-links.
\end{enumerate}

\begin{figure}[htbp]
\centering
\begin{tikzpicture}[x=1.16cm,y=1cm,
 piece/.style={draw,minimum height=7mm,minimum width=9mm,rounded corners=2pt,fill=white},
 rl/.style={line width=1.5pt,ink},
 ll/.style={line width=.75pt}]
\foreach \i in {0,...,9}{
 \node[piece] (d\i) at (\i,0) {$D_{\i}$};
}
\node[piece,fill=black!6] (z) at (4.5,1.22) {$J_1$};
\foreach \i/\j in {0/1,2/3,4/5,6/7,8/9}
 \draw[rl] (d\i)--node[below=1pt,font=\scriptsize] {$R$} (d\j);
\foreach \i/\j in {1/2,3/4,5/6,7/8}
 \draw[ll] (d\i)--node[above=1pt,font=\scriptsize] {$L$} (d\j);
\draw[ll,rounded corners=5pt] (d0.north)|-(z.west) (d9.north)|-(z.east);
\end{tikzpicture}

\medskip
\begin{tikzpicture}[x=1.12cm,y=.78cm,
 dot/.style={circle,draw,inner sep=0pt,minimum size=6.4mm,font=\small},
 part/.style={draw,rounded corners=1.5pt,minimum width=7mm,minimum height=4.8mm,inner sep=0pt,font=\small}]
\foreach \x/\na/\nb/\nc/\nd/\f/\g/\ty in {0/\lp/\lpp/\lm/4/positive/negative/L,5/\rmone/\rmtwo/\rp/5/negative/positive/R}{
\begin{scope}[xshift=\x cm]
\foreach \side in {0,2}{
\node[dot,fill=\f] (a\side) at (\side,3) {$\na$};
\node[dot,fill=\f] (b\side) at (\side,2) {$\nb$};
\node[dot,fill=\g] (c\side) at (\side,1) {$\nc$};
\node[part,fill=\f] (s\side) at (\side,-.15) {$A_{\nd}$};
}
\draw (a0)--(b2) (b0)--(a2) (c0)--(c2);
\draw[line width=2.2pt,black!72] (s0)--(s2);
\node at (1,4) {\small $\ty$-link};
\end{scope}}
\end{tikzpicture}
\caption{The graph $H$ for $s=1$ and the two types of links between copies of $D$. The thick lines in the lower drawings represent complete bipartite graphs. Positive vertices are blue and negative vertices are orange.}\label{fig:ring}
\end{figure}
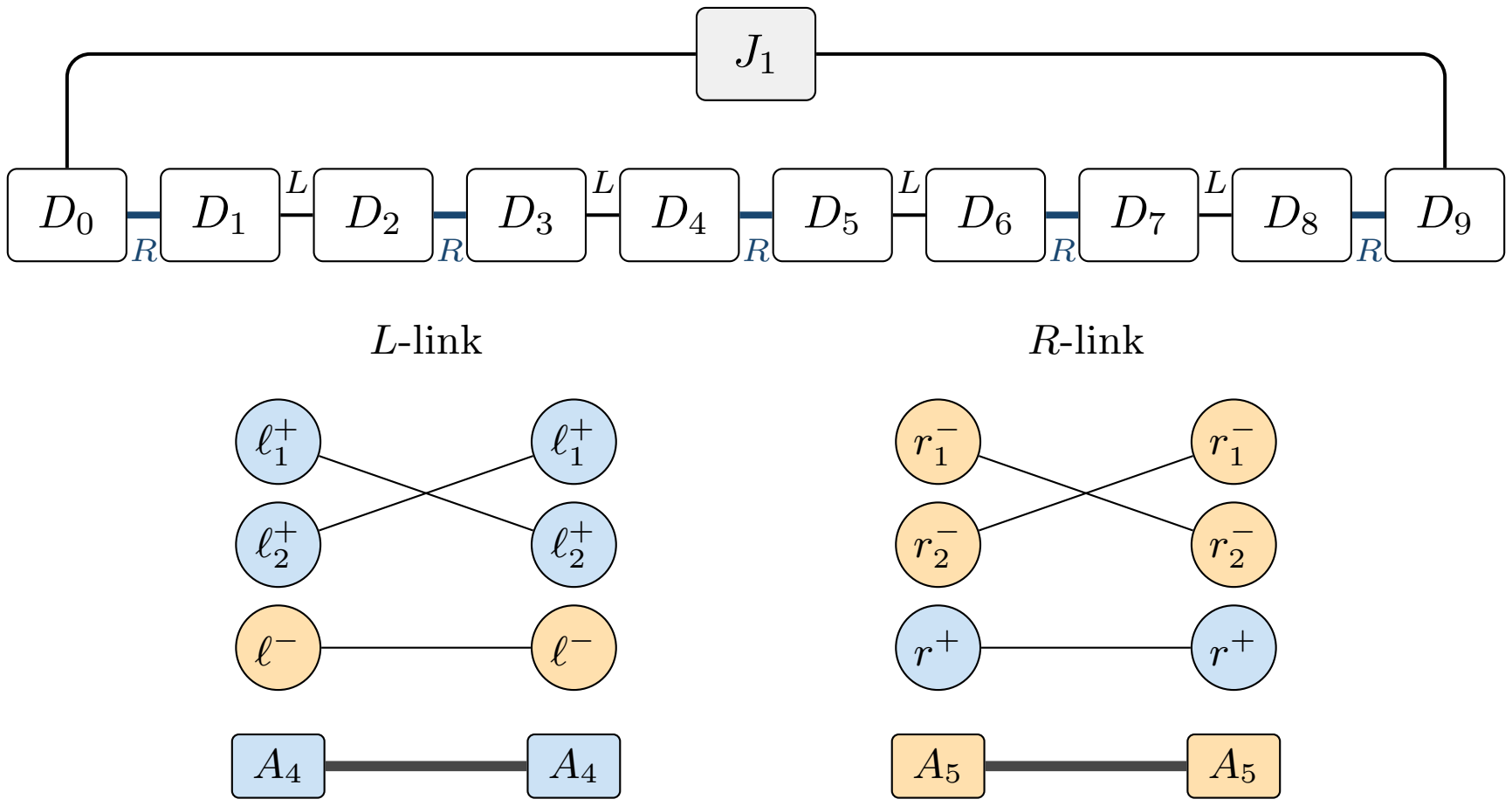

Denote the resulting graph by $H$. Figure~\ref{fig:ring} illustrates the case $s=1$, in which the chain starts and ends at $J_1$. Each link joins vertices of equal signs. We call an edge of a link \emph{positive} or \emph{negative} according to the common sign of its ends. Each $L$-link has a unique negative edge and each $R$-link a unique positive edge.

When all parameters equal $k$, the order of $H$ is
\[
 s\bigl(2k+10(10k+14)\bigr)=s(102k+140).
\]
Increasing $m_1$ in a single copy by one adds two vertices. Thus $H$ can have any even order at least $s(102k+140)$.

\begin{lemma}\label{lem:conn}
We have $\kappa(H)=\delta(H)=k$.
\end{lemma}
\begin{proof}
Delete strictly fewer than $k$ vertices. In each copy of $D$ all sets $A_i$ and $B_i$ remain nonempty. Hence the five graphs $Q_i$ together with the edges between consecutive $A_i$ remain connected. Each surviving vertex of $L_0\cup R_0\cup\{\tm\}$ still has a neighbour in their union by Table~\ref{tab:neighbours}. Each $J_j$ also remains connected. Every link contains a $K_{k,k}$ and so retains an edge. Thus $H$ is $k$-connected. In each $J_j$ the vertex $u_3^-$ has degree $k$.
\end{proof}

\subsection{A cycle forced by a chain}

The next lemma will serve two purposes. It rules out a Hamiltonian cycle in $H$. We will also use it later to show that a certain graph has no Hamiltonian path, since such a path would need an end in each of three disjoint subgraphs.

\begin{figure}[htbp]
\centering
\begin{tikzpicture}[x=1cm,y=1cm,font=\small]
\foreach \i in {0,1,2,3}{
 \begin{scope}[xshift={3.25*\i cm}]
 \draw[rounded corners=3pt,fill=black!3] (-1,-.53) rectangle (1,.53);
 \node at (0,.86) {$D_{\i}$};
 \ifodd\i \def\leftside{1}\else\def\leftside{-1}\fi
 \node[fill=positive,rounded corners=1pt,inner sep=2pt] at (.6*\leftside,0) {$\lp$};
 \node[fill=negative,rounded corners=1pt,inner sep=2pt] at (-.6*\leftside,0) {$A_5$};
 \end{scope}
}
\foreach \a in {0,6.5}{
 \draw[thick] (\a+1,0)--node[above] {$R$} (\a+2.25,0);
}
\draw[thick,dashed] (4.25,0)--node[above=2pt] {$L$} (5.5,0);
\draw[very thick,red!70!black] (4.74,-.135)--(5.01,.135) (4.74,.135)--(5.01,-.135);
\end{tikzpicture}
\caption{Why a path in $F$ cannot pass through $D_0,\ldots,D_3$ if the ten copies of $D$ in the chain of value zero induce an acyclic subgraph of $F$. Only the negative edge of each $R$-link and the required positive edge of the middle $L$-link are shown. The two negative edges have their ends in $A_5$, forcing the missing edge $(\lp,\lp)$ by Lemma~\ref{lem:two}.}\label{fig:four}
\end{figure}
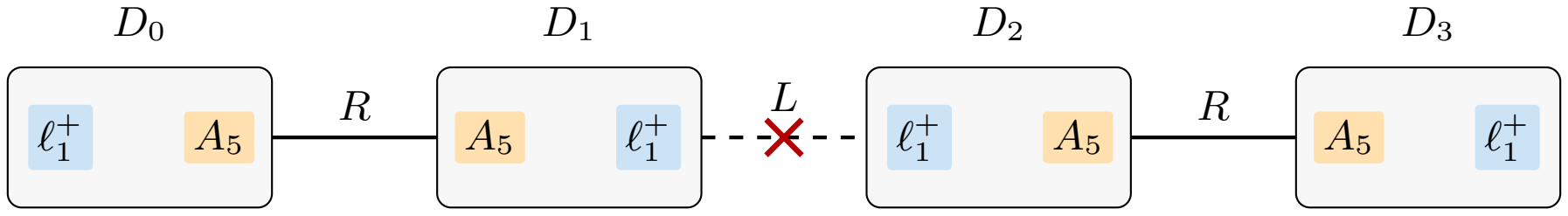

\begin{lemma}\label{lem:force}
Let $F$ be a spanning subgraph of $H$ in which every vertex has degree two, except that in each $J_j$ at most one positive and at most one negative vertex may have degree one. Then $F$ contains a cycle lying entirely in the ten copies of $D$ of a single chain.
\end{lemma}
\begin{proof}
For each link, subtract the number of its negative edges in $F$ from the number of its positive edges in $F$. Call the result the \emph{value} of the link. At each member the sum of the values of the two incident links equals the sum of the degrees in $F$ of its positive vertices minus the corresponding sum for its negative vertices. Indeed, each internal edge contributes equally to the two degree sums.

Since each copy of $D$ is balanced, the values along a chain alternate between $\lambda$ and $-\lambda$, where $\lambda$ is the value of its first link. Its last link also has value $\lambda$. Write $\lambda_j$ for this common value for the chain from $J_j$ to $J_{j+1}$. At $J_j$ the two degree sums differ by at most one, so
\[
 |\lambda_{j-1}+\lambda_j|\leq 1 \qquad (1\leq j\leq s).
\]
If all the $\lambda_j$ were nonzero, consecutive ones would have opposite signs, since they are integers. This is impossible as $s$ is odd.

Fix a chain whose eleven links all have value zero. Each link has only one edge of one of the two signs. Hence $F$ uses either no edge of the link or precisely two edges, one of each sign.

Suppose that $F$ contains no cycle entirely within $D_0,\ldots,D_9$ of this chain. Every vertex of these ten copies has degree two in $F$. Thus, starting at a vertex of $D_4$ and following edges of $F$ without retracing an edge, we must eventually leave the chain. To leave at the $D_0$ end we must pass through $D_3,D_2,D_1,D_0$, and to leave at the $D_9$ end we must pass through $D_6,D_7,D_8,D_9$. We show that neither is possible.

In either group of four copies, the links between consecutive copies are of types $R,L,R$ in that order. To pass through the group, the path must cross each $D_i$ from one incident link to the other at least once, even if it visits $D_i$ more than once. In particular, both links are used. Their four ends in $D_i$ are distinct, two in $L$ and two in $R$, with one of each sign in each set. Since $F[V(D_i)]$ contains no cycle, it consists of two disjoint paths spanning $D_i$. One of these is an $L$--$R$ path, so the other must be one as well.

Consider the negative edge used in either of the two $R$-links. By Lemma~\ref{lem:two} neither end can be $\rmone$. This excludes both $(\rmone,\rmtwo)$ and $(\rmtwo,\rmone)$, so the edge joins the two sets $A_5$. By the second assertion of the same lemma, in each of the four copies the positive edge used in the incident $L$-link must have its end at $\lp$. The middle $L$-link would therefore have to contain $(\lp,\lp)$, which it does not (see Figure~\ref{fig:four}). This contradiction proves the lemma.
\end{proof}

\subsection{Hamiltonicity after the deletion of a vertex}

\begin{lemma}\label{lem:deletion}
For every vertex $z$ of $H$, the graph $H-z$ has a Hamiltonian cycle. Moreover, this cycle can be chosen to contain the edge $u_2^+u_3^-$ in each $J_j$ with $z\notin V(J_j)$.
\end{lemma}
\begin{proof}
We shall use one edge of each link, chosen from its three individually specified edges. In each copy of $D$ these edges meet the triples $L_0$ and $R_0$. In $J_j$ the corresponding triples of vertices are $\{u_1^+,u_2^+,u_1^-\}$ and $\{u_2^+,u_3^+,u_2^-\}$.

First take a Hamiltonian path in the member containing $z$, with $z$ deleted. If the member is a copy of $D$, use Lemma~\ref{lem:one}(ii). If it is $J_j$, take an alternating path with ends $u_1^-,u_2^-$ if $z$ is positive, and $u_1^+,u_3^+$ if $z$ is negative. In either case the ends have the same sign. Select the corresponding two link edges, one on either side of this member.

Starting with one of these edges and going round the cyclic sequence, change the prescribed sign each time we pass through an intact member. As there are $11s-1$ intact members, an even number, we arrive at the sign of the edge already selected on the other side. In each remaining link choose any of the three specified edges of the prescribed sign.

In each intact member the two selected vertices have opposite signs. In a copy of $D$ they can be joined by a Hamiltonian path by Lemma~\ref{lem:one}(i). In $J_j$ let the selected vertices be $u_a^+$ and $u_b^-$. Since $b\in\{1,2\}$, we may start an alternating path at $u_a^+$ with $u_a^+u_3^-$ if $a=2$, and with $u_a^+u_3^-u_2^+$ otherwise. In both cases we can complete the path by alternating through the remaining vertices, reserving $u_b^-$ for last. This ensures that the path contains $u_2^+u_3^-$. Together the paths and the selected edges form the required cycle.
\end{proof}

Theorem~\ref{thm:main} now follows directly from these lemmas.
\begin{proof}[Proof of Theorem~\ref{thm:main}]
Take $s=1$ and choose the parameters so that $H$ has order $n$. By Lemma~\ref{lem:conn}, $\kappa(H)=\delta(H)=k$. A Hamiltonian cycle of $H$ would, by Lemma~\ref{lem:force}, contain a cycle disjoint from $J_1$, which is impossible. Lemma~\ref{lem:deletion} now gives the result.
\end{proof}

\section{Hypotraceable graphs}\label{sec:trace}

Fix $k\geq 3$ and put $t=\lceil k/2\rceil$ and $s=s_k$. Thus $s$ is the least odd integer at least $t$. Take three disjoint graphs $H_0,H_1,H_2$ as constructed in Section~\ref{sec:construction}. Denote the copy of $J_j$ in $H_c$ by $J_{c,j}$. For $c\in\{0,1,2\}$ and $1\leq j\leq t$, write $x_{c,j}$ and $y_{c,j}$ for the vertices $u_2^+$ and $u_3^-$, respectively, of $J_{c,j}$. Add the edges
\[
 y_{c,j}x_{c+1,j}\qquad (c=0,1,2,\quad 1\leq j\leq t),
\]
where the first subscript is read modulo three. We call these edges \emph{outer edges}. They form a matching, with exactly $2t$ edges leaving each $H_c$. Denote the resulting graph by $W$.

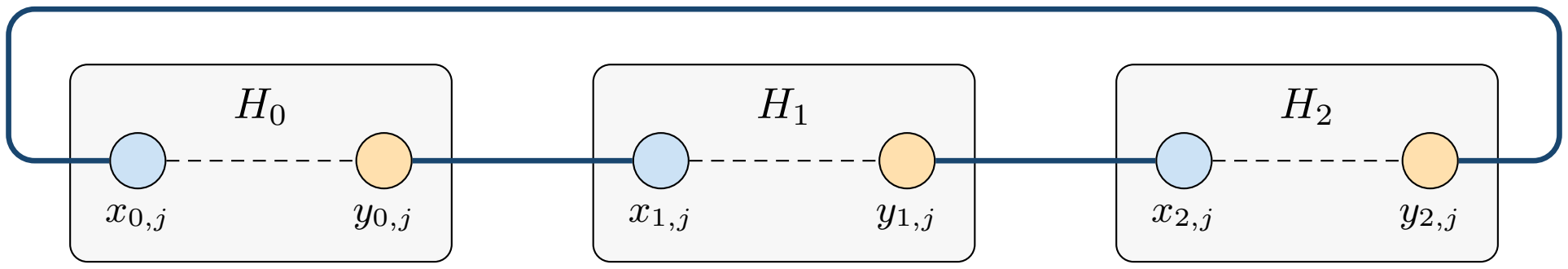
\begin{figure}[htbp]
\centering
\begin{tikzpicture}[x=1cm,y=1cm,
 box/.style={draw,rounded corners=4pt,minimum width=3.1cm,minimum height=1.6cm,fill=black!3},
 dot/.style={circle,draw,inner sep=0pt,minimum size=4.5mm},
 outer/.style={ink,line width=1.25pt}]
\foreach \c in {0,1,2}{
 \node[box] at (4.25*\c,0) {};
 \node at (4.25*\c,.46) {$H_{\c}$};
 \node[dot,fill=positive,label=below:{\small $x_{\c,j}$}] (x\c) at (4.25*\c-1,.02) {};
 \node[dot,fill=negative,label=below:{\small $y_{\c,j}$}] (y\c) at (4.25*\c+1,.02) {};
 \draw[densely dashed] (x\c)--(y\c);
}
\draw[outer] (y0)--(x1) (y1)--(x2);
\draw[outer,rounded corners=6pt] (y2)--(10.55,.02)--(10.55,1.25)--(-2.05,1.25)--(-2.05,.02)--(x0);
\end{tikzpicture}
\caption{The three outer edges for a fixed $j$. The dashed edges belong to the subgraphs $J_{0,j},J_{1,j},J_{2,j}$, respectively. If a vertex of $H_1$ outside $J_{1,j}$ is deleted, we open a Hamiltonian cycle of the remaining part of $H_1$ at the dashed edge and extend the resulting path into $H_0$ and $H_2$.}\label{fig:outer}
\end{figure}

\begin{lemma}\label{lem:wconn}
We have $\kappa(W)=\delta(W)=k$.
\end{lemma}
\begin{proof}
After deleting fewer than $k$ vertices, each $H_c$ remains connected by Lemma~\ref{lem:conn}. If the resulting graph were disconnected, one of these three subgraphs would be separated from both others. This would require meeting all $2t\geq k$ pairwise disjoint outer edges leaving it. Thus $\kappa(W)\geq k$.

For $k\geq 4$ the vertex $u_4^-$ of any $J_{c,j}$ still has degree $k$. For $k=3$ we have $t=2$ and $s=3$, so $u_3^-$ in $J_{0,3}$ has degree three. This proves equality in both cases.
\end{proof}

\begin{lemma}\label{lem:wpath}
The graph $W$ has no Hamiltonian path.
\end{lemma}
\begin{proof}
Suppose that $Q$ is a Hamiltonian path of $W$. Some $H_c$ contains neither end of $Q$. Every vertex of $H_c$ therefore has degree two in $Q$. On restricting $Q$ to $H_c$, only the ends of outer edges can lose an incident edge, and each loses at most one. In each $J_{c,j}$ these vertices are confined to $u_2^+$ and $u_3^-$, which have opposite signs. By Lemma~\ref{lem:force} the restriction contains a cycle, a contradiction.
\end{proof}

\begin{lemma}\label{lem:wdel}
For every $z\in V(W)$, the graph $W-z$ has a Hamiltonian path.
\end{lemma}
\begin{proof}
We first note that each $H_c$ has a Hamiltonian path starting at any prescribed vertex $v$. Indeed, choose a neighbour $u$ of $v$. By Lemma~\ref{lem:deletion}, $H_c-v$ has a Hamiltonian cycle. Delete one of its edges incident with $u$ and add $uv$.

By cyclically relabelling the three graphs we may assume that $z\in V(H_1)$. Since $t\geq 2$, we can choose $j\leq t$ such that $z$ does not belong to $J_{1,j}$. Lemma~\ref{lem:deletion} gives a Hamiltonian cycle of $H_1-z$ containing $x_{1,j}y_{1,j}$. Deleting this edge leaves a Hamiltonian path with ends $x_{1,j}$ and $y_{1,j}$. Use the outer edges $y_{0,j}x_{1,j}$ and $y_{1,j}x_{2,j}$ to join this path to Hamiltonian paths of $H_0$ and $H_2$ starting at $y_{0,j}$ and $x_{2,j}$, respectively (see Figure~\ref{fig:outer}). The result is a Hamiltonian path of $W-z$.
\end{proof}

Now Theorem~\ref{thm:path} follows directly.
\begin{proof}[Proof of Theorem~\ref{thm:path}]
Choose $H_0$ and $H_2$ of order $s_k(102k+140)$ and $H_1$ of order $n-2s_k(102k+140)$. The latter order is even and at least $s_k(102k+140)$, so all three choices are possible. The result follows from Lemmas~\ref{lem:wconn}, \ref{lem:wpath} and~\ref{lem:wdel}.
\end{proof}

\section{Concluding remarks}

For $j\geq 1$, let $\Gamma(j,j)$ denote the class of graphs of order $n$ whose longest cycles have $n-j$ vertices and in which every set of $j$ vertices is missed by some longest cycle. Define $\Pi(j,j)$ analogously for paths\footnote{We also require here that $n\geq j+2$ to exclude the edgeless graph of order $j+1$.}. Gr\"unbaum~\cite[Remark~7]{Gr74} conjectured that both classes are empty for every $j\geq 2$. Thomassen~\cite[Problem~3, p.~569]{Thomassen78} explicitly endorsed this conjecture for
$j=2$.

If $G\in\Gamma(2,2)$, then for every vertex $v$ the graph $G-v$ is hypohamiltonian. Indeed, a Hamiltonian cycle of $G-v$ would be too long, whereas $G-\{v,w\}$ is Hamiltonian for every $w\neq v$. Similarly, if $G\in\Pi(2,2)$, then every $G-v$ is hypotraceable. Consequently, $G$ must be at least $4$-connected in the first case and at least $3$-connected in the second, since every hypohamiltonian graph is $3$-connected and every hypotraceable graph is $2$-connected.

Now suppose that $G$ is $k$-connected. Then $G-v$ is $(k-1)$-connected for every $v$. An upper bound of $c$ on the connectivity of hypohamiltonian graphs would therefore rule out all $(c+2)$-connected graphs in $\Gamma(2,2)$, and the analogous argument applies to $\Pi(2,2)$. For example, if all hypohamiltonian graphs had connectivity three, every graph in $\Gamma(2,2)$ would be critically $4$-connected, that is, it would have connectivity four and deleting any vertex would lower its connectivity.

Theorems~\ref{thm:main} and~\ref{thm:path} show that no such upper bound exists for hypohamiltonian or hypotraceable graphs. Thus, however large $k$ is, the requirement that $G-v$ be $(k-1)$-connected is compatible with hypohamiltonicity as well as with hypotraceability. The difficulty is to realise the required property for \emph{all} vertex deletions of the same graph.

\section*{Use of AI}

Following extensive interaction with the author, Claude Opus 5.5 (Anthropic) found a construction of a 4-connected hypohamiltonian graph. The author subsequently proposed the key idea that led to the generalization to $k$-connected hypohamiltonian graphs and established the connection to $k$-connected hypotraceable graphs. The initial draft of the manuscript was written by the author. ChatGPT 6.2 (OpenAI) was subsequently used to substantially improve the exposition, including the presentation of the proofs, figures and tables. The author further streamlined the arguments and carefully verified all proofs. The author takes full responsibility for the contents of this paper.

\end{document}